\documentclass[11pt,a4paper]{article}
\usepackage[margin=30mm]{geometry}
\usepackage{amsmath,amssymb,amsthm}
\usepackage[hidelinks]{hyperref}
\newtheorem{theorem}{Theorem}
\newtheorem{proposition}[theorem]{Proposition}
\newtheorem{corollary}[theorem]{Corollary}
\theoremstyle{remark}
\newtheorem{remark}[theorem]{Remark}
\newcommand{\OO}{\mathcal O}
\newcommand{\Var}{\operatorname{Var}}
\newcommand{\rk}{\operatorname{rk}}
\newcommand{\rdet}{\widehat{\det}}

\title{\vspace{-2em}{\bf On Viehweg's determinant conjecture\\ for algebraic fiber spaces}}
\author{Gilberto Bini}

\begin{document}
\maketitle

\begin{abstract}
\noindent We compare the reflexive determinants of relative pluricanonical direct
images under birational modifications of algebraic fiber spaces with
general fiber having at most canonical singularities. Combining this comparison with Kawamata's
positivity theorem yields a singular version of the determinant
inequality, assuming the existence of a good minimal model of a sufficiently general fiber. We will also explain how the recent statement
by Hu, Ji and Liu on good minimal models would remove this additional assumption.
\end{abstract}

\noindent\textbf{Keywords:} Viehweg conjecture; pluricanonical direct images;
variation; good minimal models.\\
\textbf{2020 MSC:} 14E30, 14D06.

\section{Introduction and statement}
Throughout, varieties are defined over $\mathbb C$. An algebraic fiber
space is a surjective morphism with connected fibers between normal
projective varieties. By a projective klt variety we mean a normal
projective $\mathbb Q$-factorial variety $X$ such that $(X,0)$ is klt.
For an algebraic fiber space $f:X\to U$ between such varieties, let
$K_f=K_X-f^*K_U$. For positive integers $m$ such that $mK_f$ is Cartier,
set
\[
 E_m(f)=f_*\OO_X(mK_f),\qquad
 L_m(f)=\rdet E_m(f)
       =\left(\bigwedge^{\rk E_m(f)} E_m(f)\right)^{\vee\vee},
\]
where the latter notation is used only when the generic rank is positive.
The direct image is torsion-free; its reflexive determinant is a rank-one
reflexive sheaf. On a $\mathbb Q$-factorial base, we compute its Iitaka
dimension via reflexive powers. Variation $\Var(f)$ is taken in the
birational sense of Kawamata \cite{Kaw}.
 
\noindent Viehweg's determinant conjecture (often denoted $Q_{n,m}$) predicts
bigness of a relative pluricanonical determinant for fiber spaces of
maximal variation with nonnegative Kodaira dimension of the general
fiber. The case of fibers of general type, that is, when $K_F$ is big
(or equivalently $\kappa(F,K_F)=\dim F$), was established by
Koll\'ar \cite{Kollar}; see also \cite[Section 1]{PS}.
Kawamata's positivity theorem \cite[Theorem 1.1]{Kaw} establishes the
determinant inequality when the geometric generic fiber admits a good
minimal model. We use its asymptotic form for sufficiently large and
divisible pluricanonical degrees; see also
\cite[Section 2.1, (2.0.1)]{Taji}.

\noindent The recent preprint of Hu, Ji and Liu \cite[Theorem 1.1]{HJL}
provides a good minimal model theorem in the relative setting.
We will isolate the birational comparison and explain how their theorem,
once invoked, can remove one of our hypothesis in the main result.

\begin{theorem}\label{thm:main}
Let $f:X\to U$ be an algebraic fiber space between projective klt varieties,
with $0<\dim U<\dim X$. Assume that a sufficiently general fiber $F$ has
at most canonical singularities and $\kappa(F,K_F)\geq 0$.
Assume furthermore that the geometric generic fiber admits a good
minimal model defined over $\mathbb C(U)$. Then
\[
 \kappa(U,L_m(f))\geq \Var(f)
\]
for sufficiently large and divisible positive integers $m$.
In particular, when $\Var(f)=\dim U$, i.e., the variation is maximal, the determinant $L_m(f)$ is big.
\end{theorem}

\noindent The key point is a comparison that does not require the existence of
good minimal models.

\paragraph{AI disclosure.}
Artificial intelligence tools were used for proofreading and improving 
the clarity and organization of the exposition, with particular attention 
to distinguishing the birational contribution from the conditions 
discussed in the final section. The authors take full responsibility for the content of the manuscript.

\section{Birational comparison}
\begin{proposition}\label{prop:compare}
Suppose $f:X\to U$ is as in Theorem~\ref{thm:main}, without its good
minimal model assumption. There exists an algebraic fiber space
$\lambda:S\to T$ between smooth projective varieties birational to $f$.
For every sufficiently divisible positive integer $m$ for which
$E_m(f)$ has positive rank, and every $k\geq 1$, there is an injection
\[
 H^0(T,L_m(\lambda)^{\otimes k})
 \hookrightarrow H^0(U,L_m(f)^{[k]}),
\]
where $L^{[k]}=(L^{\otimes k})^{\vee\vee}$. In particular,
$\kappa(U,L_m(f))\geq\kappa(T,L_m(\lambda))$.
\end{proposition}
\begin{proof}
Choose a projective resolution $r:T\to U$ and a projective resolution
$S$ of the main component of $X\times_U T$. We obtain a commutative
diagram
\[
\begin{array}{ccc}
 S&\xrightarrow{\rho}&X\\
 \lambda\downarrow&&\downarrow f\\
 T&\xrightarrow{r}&U
\end{array}
\]
in which the horizontal morphisms are birational. Since $f_*\mathcal O_X=\mathcal O_U$ and $\rho_*\mathcal O_S=\mathcal O_X$, we have $r_*\lambda_*\mathcal O_S=\mathcal O_U$. As $r$ is birational, it follows that $H^0(S_\eta,\mathcal O_{S_\eta})=\mathbb C(T) \simeq \mathbb C(U)$, where $\eta$ is the generic point. Thus the generic fiber of $\lambda$ is geometrically connected. By Stein factorization and the normality of $T$, the morphism $\lambda$ has connected fibers.

\noindent Choose an open set $U^\circ\subset U$ whose complement has codimension
at least two and over which $r$ is an isomorphism. Use a superscript
$\circ$ for the restrictions to this open set and identify
$T^\circ$ with $U^\circ$. We choose compatible canonical divisors.
By the discrepancy formula, we have
\[
 K_{\lambda^\circ}=(\rho^\circ)^*K_{f^\circ}+A^+-A^-,
\]
where $A^\pm$ are effective exceptional $\mathbb Q$-divisors with
disjoint supports. For $m$ sufficiently divisible write the projection formula and recall that $A^+$ is rational. Thus, we have
\[
 \begin{aligned}
 \rho^\circ_*\OO_{S^\circ}(mK_{\lambda^\circ})
 &\subseteq \OO_{X^\circ}(mK_{f^\circ})
        \otimes\rho^\circ_*\OO_{S^\circ}(mA^+)\\
 &=\OO_{X^\circ}(mK_{f^\circ}).
 \end{aligned}
\]
Direct image over the common base gives
$E_m(\lambda)|_{T^\circ}\hookrightarrow E_m(f)|_{U^\circ}$.
For a general point of the base the induced morphism of fibers is a
resolution, after shrinking the open set for this assertion if necessary.
Since the original general fiber has canonical singularities, its
plurigenera agree with those of the resolution. Generic base change
therefore gives equality of the generic ranks. Taking exterior powers
and double duals yields an injection
\[
 L_m(\lambda)|_{T^\circ}\hookrightarrow L_m(f)|_{U^\circ}.
\]
The left side is invertible, since $T$ is smooth. Taking powers
and reflexive hulls, restricting sections, and using normality of $U$
and extension of reflexive sheaves across codimension two gives
\[
 \begin{aligned}
 H^0(T,L_m(\lambda)^{\otimes k})
 &\hookrightarrow H^0(U^\circ,L_m(f)^{[k]}|_{U^\circ})\\
 &\simeq H^0(U,L_m(f)^{[k]}).
 \end{aligned}
\]
The comparison of Iitaka dimensions follows by comparing the growth of
these dimensions.
\end{proof}
\begin{remark}
If $U$ is a smooth curve we may take $T=U$. Then the inclusion of
the direct images has torsion cokernel $Q_m$, so
\[
 L_m(f)\simeq L_m(\lambda)\otimes\OO_U(D_m),\qquad
 D_m=\sum_{p\in U}\operatorname{length}_{\OO_{U,p}}(Q_{m,p})p\geq0.
\]
If $U$ is smooth and $X$ has canonical singularities, we may again
take $T=U$ and $A^-=0$. The original inclusion is then an isomorphism.
\end{remark}
\section{Application and dependence on abundance}
\begin{proof}[Proof of Theorem~\ref{thm:main}]
Apply Proposition~\ref{prop:compare}. The geometric generic fibers of
$f$ and $\lambda$ are birational, and their function fields of definition
$\mathbb C(U)$ and $\mathbb C(T)$ agree. Hence the good minimal model
assumption applies to $\lambda$. Kawamata's positivity inequality
\cite[Theorem 1.1]{Kaw}, in the asymptotic form discussed in
\cite[Section 2.1]{Taji} (footnote 2), gives
\[
 \kappa(T,L_m(\lambda))\geq\Var(\lambda)
\]
for sufficiently large and divisible $m$. We choose $m$ also divisible
by the Cartier index of $K_f$ and such that the generic rank is positive.
Birational invariance of variation and the proposition now give the
claimed inequality. For maximal variation this is equality with
$\dim U$, which is precisely bigness.
\end{proof}
\begin{corollary}[Conditional on the good minimal model theorem of
Hu--Ji--Liu]\label{cor:gmm}
If the relative good minimal model statement of \cite[Theorem 1.1]{HJL}
holds, the good minimal model hypothesis in Theorem~\ref{thm:main}
can be omitted.
\end{corollary}
\begin{proof}
Let $\lambda:S\to T$ be the smooth model provided by
Proposition~\ref{prop:compare}. Since the sufficiently general fiber
of $\lambda$ has nonnegative Kodaira dimension, there exists a positive
integer $a$ such that $\lambda_*\OO_S(aK_S)$ has positive generic rank.
For a sufficiently ample Cartier divisor $H$ on $T$, the projection
formula gives
\[
 H^0(S,\OO_S(aK_S+\lambda^*H))
 = H^0(T,\lambda_*\OO_S(aK_S)\otimes\OO_T(H))\ne 0.
\]
Thus $aK_S+\lambda^*H$ is linearly equivalent to an effective divisor.
As $\lambda^*H$ is numerically trivial over $T$, the canonical divisor
$K_S$ is pseudo-effective over $T$.

\noindent The recent relative good minimal model theorem of Hu, Ji and Liu
\cite[Theorem 1.1]{HJL}, applied to the smooth pair $(S,0)$ over $T$,
then yields a good minimal model over $T$. Restricting this model
to the generic fiber yields a good minimal model defined over
$\mathbb C(T)$. Its base change to the algebraic closure of
$\mathbb C(T)$ is a good minimal model of the geometric generic fiber
of $\lambda$, and hence of $f$ up to birational equivalence.
Theorem~\ref{thm:main} now applies.
\end{proof}

\noindent The statement in \cite{HJL} is a recent preprint. The birational comparison
above is independent of it; the removal of the good minimal model
hypothesis is presented separately to make this dependence explicit.

\end{document}